\documentclass[reqno]{amsart}
\usepackage{amsmath, amsthm, amscd, amssymb, amsfonts, amsbsy}
\usepackage{latexsym, color, enumerate}
\usepackage{mathrsfs}
\usepackage{pxfonts}
\usepackage{bbm}
\usepackage{mathtools}
\usepackage{graphicx}
\usepackage{tikz}
\usetikzlibrary{arrows.meta,decorations.pathreplacing}
\usepackage{todonotes}
\usepackage{marginnote}

\theoremstyle{plain}
\newtheorem{theorem}[equation]{Theorem}
\newtheorem{lemma}[equation]{Lemma}

\newtheorem{proposition}[equation]{Proposition}

\theoremstyle{definition}

\theoremstyle{remark}

\newcommand{\dist}{\operatorname{dist}}

\newcommand{\loc}{\operatorname{loc}}

\DeclareMathOperator{\tr}{tr}
\DeclareMathOperator{\dv}{div}

\DeclareMathOperator*{\osc}{osc}
\DeclareMathOperator{\supp}{supp}
\numberwithin{equation}{section}

\providecommand{\abs}[1]{\lvert#1\rvert}

\providecommand{\norm}[1]{\lVert#1\rVert}

\renewcommand{\vec}[1]{\boldsymbol{#1}}

\begin{document}
\title[Harnack inequality]{Direct proofs of Harnack inequalities for elliptic and parabolic equations in double divergence form}

\author[H. Dong]{Hongjie Dong}
\address[H. Dong]{Division of Applied Mathematics, Brown University,
182 George Street, Providence, RI 02912, United States of America}
\email{Hongjie\_Dong@brown.edu}
\thanks{H. Dong was partially supported by the NSF under agreement DMS-2350129.}

\author[S. Kim]{Seick Kim}
\address[S. Kim]{Department of Mathematics, Yonsei University, 50 Yonsei-Ro, Seodaemun-gu, Seoul 03722, Republic of Korea}
\email{kimseick@yonsei.ac.kr}
\thanks{S. Kim is supported by the National Research Foundation of Korea (NRF) under agreement NRF-2022R1A2C1003322.
S. Kim is affiliated with the Intelligent Computational Science Institute (IN2CSI), Yonsei University, 50 Yonsei-Ro, Seodaemun-gu, Seoul 03722, Republic of Korea.}

\author[S. Lee]{Sungjin Lee}
\address[S. Lee]{Department of Mathematics, Sogang University, 35 Baekbeom-ro, Mapo-gu, Seoul 04107, Republic of Korea}
\email{sungjinlee@sogang.ac.kr}


\begin{abstract}
We give direct proofs of the Harnack inequalities for nonnegative solutions of elliptic and parabolic equations in double divergence form without relying on the theory of normalized adjoint solutions or compactness arguments.
The coefficients are assumed to have Dini mean oscillation, only in the spatial variables in the parabolic case.
We also give alternative proofs of Gaussian bounds for the fundamental solution.
The proof of the upper bound uses only an exponential decay estimate and the semigroup property and applies equally to systems.
We also construct a counterexample showing that the $L^1$ Dini mean oscillation condition is strictly weaker than its $L^p$ counterpart for every $p>1$.
\end{abstract}

\maketitle

\section{Introduction}
We consider the elliptic and parabolic operators in double divergence form
\[
L^\ast u=\dv^2(\mathbf A u),\qquad P^\ast u=-\partial_t u-\dv^2(\mathbf A u),
\]
which are the formal adjoints of the operators in non-divergence form
\[
Lu=\tr(\mathbf A D^2u),\qquad Pu=\partial_t u-\tr(\mathbf A D^2u),
\]
respectively.
Here $\dv^2(\mathbf A u)=D_{ij}(a^{ij}u)$ and we use the summation convention over repeated indices.
The coefficient matrix $\mathbf A$ is symmetric, defined on $\mathbb R^d$ or $\mathbb R^{d+1}$, respectively, and satisfies the uniform ellipticity condition
\begin{equation}	\label{eq1431fri}
\lambda\abs{\xi}^2\le a^{ij}\xi_i\xi_j\le\lambda^{-1}\abs{\xi}^2,\qquad \xi\in\mathbb R^d,
\end{equation}
for some $\lambda\in(0,1]$.

We write $B_r(x_0)$ for the ball of radius $r$ centered at $x_0$ and omit the center when it is clear from the context.
In the elliptic case, set
\[
\omega_{\mathbf A}(r)=\sup_{x_0\in\mathbb R^d} \fint_{B_r(x_0)}\abs{\mathbf A-\bar{\mathbf A}_{B_r(x_0)}}\,dx, \qquad \bar{\mathbf A}_B=\fint_B\mathbf A\,dx.
\]
We say that $\mathbf A$ has Dini mean oscillation and write $\mathbf A\in\mathrm{DMO}$ if
\[
\int_0^1\frac{\omega_{\mathbf A}(r)}r\,dr<\infty.
\]
In the parabolic case, for $C=(t_0,t_0+r^2)\times B_r(x_0)$, set
\[
\omega_{\mathbf A}^x(r)=\sup_C\fint_C
\abs{\mathbf A-\bar{\mathbf A}_{B_r(x_0)}(t)}\,dx\,dt,
\qquad
\bar{\mathbf A}_B(t)=\fint_B\mathbf A(t,x)\,dx,
\]
where the supremum is taken over all such cylinders.
We say that $\mathbf A$ has Dini mean oscillation in the spatial variables and write $\mathbf A\in\mathrm{DMO}_x$ if
\[
\int_0^1\frac{\omega_{\mathbf A}^x(r)}r\,dr<\infty.
\]

By an adjoint solution of $L^\ast u=0$ (respectively, $P^\ast u=0$) in an open set $\Omega$, we mean a function $u\in L^1_{\mathrm{loc}}(\Omega)$ such that
\[
\int_\Omega u L\varphi\,dx=0 \quad \left(\text{respectively, }\int_\Omega u P\varphi\,dx\,dt=0\right)
\]
for every $\varphi\in C_c^\infty(\Omega)$.
Under the above Dini mean oscillation assumptions, adjoint solutions belong to $L^p_{\mathrm{loc}}$ for every $p\in(1,\infty)$ by \cite{Kim26} and have continuous representatives by \cite{DK17,DEK21}.

The Harnack inequalities of Moser \cite{Moser61,Moser64} and Krylov--Safonov \cite{KS79,KS80,Safonov80} hold for equations in divergence and non-divergence form, respectively, if the coefficients are bounded and measurable.
In double divergence form, however, even the continuity of the coefficients does not guarantee local boundedness of adjoint solutions \cite{Bauman84a}.
Bauman \cite{Bauman84b} established an elliptic Harnack inequality for normalized adjoint solutions, obtained by dividing adjoint solutions by a fixed positive adjoint solution.
The theory was further developed by Escauriaza \cite{Esc1994,Esc2000}.
Mamedov \cite{Mamedov} established the elliptic Harnack inequality for adjoint solutions under the assumption of Dini continuous coefficients.
Under the weaker assumptions $\mathbf A\in\mathrm{DMO}$ and $\mathbf A\in\mathrm{DMO}_x$, the elliptic and parabolic Harnack inequalities were proved in \cite{DEK18,DEK21}, respectively, using normalized adjoint solutions and compactness arguments.

Our direct proofs avoid the theory of normalized adjoint solutions and compactness arguments, allowing us to track the dependence of the Harnack constants on the coefficient oscillation.
We present the short elliptic proof in Section~\ref{sec_elliptic}, although the inequality also follows from its parabolic counterpart.
In Section~\ref{sec_parabolic}, we derive the parabolic Harnack inequality from the exponential decay estimate of \cite{DKL22} and a perturbation argument in the spirit of Fabes--Stroock \cite{FS86}.
The integral lower bound obtained in the parabolic proof also yields a Gaussian lower bound in Section~\ref{sec_gaussian}.
We then obtain a Gaussian upper bound via a variant of Davies' method \cite{Davies}, which applies equally to the systems considered in \cite{DKL22}.

We do not address lower-order terms and refer to \cite{BRS23,GK24} for their treatment via the Zvonkin transformation.

By the John--Nirenberg inequality, the $L^p$ mean oscillation seminorms in BMO are equivalent for all $p\in[1,\infty)$.
Among the corresponding Dini mean oscillation conditions, the $L^1$ condition considered in this paper is the weakest by H\"older's inequality.
The question of whether the $L^1$ condition implies its $L^p$ counterpart for $p>1$ has been raised in several papers \cite{DLK20,DEK21,DP21,DJV24,LO27}.
In Appendix A, we answer this question in the negative for every $p>1$.

\section{Elliptic Harnack inequality}\label{sec_elliptic}
\begin{theorem}	\label{thm01}
Assume that $\mathbf A\in\mathrm{DMO}$.
Let $R_0>0$, $0<r<R_0/2$, and $x_0\in\mathbb R^d$.
If $u$ is a nonnegative solution of $L^\ast u=0$ in $B_{2r}(x_0)$, then
\[
\sup_{B_r(x_0)}u\le N\inf_{B_r(x_0)}u,
\]
where $N$ depends only on $d,\lambda,\omega_{\mathbf A}$, and $R_0$.
\end{theorem}

We use the doubling property of nonnegative adjoint solutions \cite[Lemma 2.0]{FS84},
\begin{equation}	\label{eq_doubling}
\int_{B_{2r}}u\le C\int_{B_r}u,
\end{equation}
provided $L^\ast u=0$ in $B_{4r}$, where $C=C(d,\lambda)$.
We also use the local boundedness and continuity estimates of \cite{DK17}.
If $u\ge 0$ satisfies $L^\ast u=0$ in $B_{2r}$ and $r\le R_0/2$, then
\begin{equation}	\label{eq_lbp}
\sup_{B_r}u\le C\fint_{B_{2r}}u,
\end{equation}
and for every $\varepsilon>0$ there exists $\delta\in(0,1/2)$ such that
\begin{equation}	\label{eq1355fri}
\osc_{B_{\delta r}}u\le\varepsilon\fint_{B_r}u.
\end{equation}
Here $C$ depends only on $d,\lambda,\omega_{\mathbf A},R_0$, and $\delta$ depends additionally on $\varepsilon$.

\begin{proof}[Proof of Theorem~\ref{thm01}]
Suppose first that $L^\ast u=0$ in $B_{8r}$ with $r\le R_0/8$.
By \eqref{eq_doubling} and \eqref{eq_lbp},
\begin{equation}	\label{eq1356fri}
\sup_{B_{2r}}u\le C\fint_{B_{4r}}u\le CM, \qquad M=\fint_{B_r}u.
\end{equation}
The case $M=0$ is trivial, so we assume $M>0$.

Let $w\in L^2(B_{4r})$ be the unique solution of the adjoint problem
\[
\left\{
\begin{aligned}
\dv^2(\bar{\mathbf A}w)&=\dv^2\left((\bar{\mathbf A}-\mathbf A)u\mathbbm{1}_{B_{2r}}\right) &&\text{in }\,B_{4r},\\
w&=0 &&\text{on }\,\partial B_{4r}.
\end{aligned}
\right.
\]
where $\bar{\mathbf A}=\bar{\mathbf A}_{B_{2r}}$.
The weak-type $(1,1)$ estimate in \cite[Lemma 2.23]{DK17} (see \cite[Remark 3.10]{DEK21} for the corrected version) and \eqref{eq1356fri} give
\[
\left(\fint_{B_{2r}}\abs{w}^{1/2}\right)^2 \le C\fint_{B_{2r}}\abs{\mathbf A-\bar{\mathbf A}}u \le C\omega_{\mathbf A}(2r)M.
\]
Set $v=u-w$.
Then $\dv^2(\bar{\mathbf A}v)=0$ in $B_{2r}$.
Since $u\ge 0$, we have
\[
v^-\le w^+ \le \abs{w}.
\]
Moreover, $v^-\in W^{1,2}_{\loc}(B_{2r})$ and is a nonnegative subsolution of $\dv(\bar{\mathbf A}Dv^-)=0$ in $B_{2r}$.
By the local boundedness estimate \cite[Theorem 4.14]{HL},
\[
a:=\sup_{B_{3r/2}}v^-\le C\left(\fint_{B_{2r}}(v^-)^{1/2}\right)^2\le C\omega_{\mathbf A}(2r)M.
\]
Replacing $v$ and $w$ with $v+a$ and $w-a$, respectively, we still have $u=v+w$, with $v$ now a nonnegative solution of $\dv^2(\bar{\mathbf A}v)=0$ in $B_{3r/2}$.
Moreover,
\begin{equation}	\label{eq1358fri}
\left(\fint_{B_r}\abs{w}^{1/2}\right)^2 \le C\omega_{\mathbf A}(2r)M.
\end{equation}
By \eqref{eq1356fri},
\[
M\le (CM)^{1/2}\fint_{B_r}u^{1/2}.
\]
Using $u^{1/2}\le v^{1/2}+\abs w^{1/2}$ and \eqref{eq1358fri}, we obtain for sufficiently small $r$
\begin{equation}	\label{eq1400fri}
\left(\fint_{B_r}v^{1/2}\right)^2\ge cM.
\end{equation}
The constant-coefficient Harnack inequality and \eqref{eq1400fri} yield
\begin{equation}	\label{eq1741fri}
\inf_{B_{r/2}}v\ge c\fint_{B_r}v\ge c_0M,
\end{equation}
where $c_0>0$ depends only on $d,\lambda,\omega_{\mathbf A}$, and $R_0$.

Choose $\delta\in(0,1/4)$ in \eqref{eq1355fri} so that $\osc_{B_{\delta r}}u\le c_0M/4$.
By \eqref{eq1358fri},
\[
\left(\fint_{B_{\delta r}}\abs w^{1/2}\right)^2\le C\delta^{-2d}\omega_{\mathbf A}(2r)M\le\frac{c_0}{2}M
\]
for $r\le r_0$ with $r_0\in(0,R_0/8]$ sufficiently small.
Thus there exists $y\in B_{\delta r}$ such that $\abs{w(y)}\le c_0M/2$.
Combining this with \eqref{eq1741fri} and the choice of $\delta$, we obtain
\[
\inf_{B_{\delta r}}u \ge u(y)-\osc_{B_{\delta r}}u \ge\frac{c_0}{4}M.
\]
Together with \eqref{eq1356fri}, this gives
\[
\sup_{B_{\delta r}}u\le C\inf_{B_{\delta r}}u, \qquad 0<r\le r_0.
\]
A standard Harnack chain of balls centered in $B_r(x_0)$ with radii $\delta\min\{r_0,r/8\}$ gives the asserted inequality.
\end{proof}

\section{Parabolic Harnack inequality}\label{sec_parabolic}
\begin{theorem}	\label{thm02}
Assume that $\mathbf A\in\mathrm{DMO}_x$.
Let $R_0>0$, $0<r<R_0/2$, and $(t_0,x_0)\in\mathbb R^{d+1}$.
If $u$ is a nonnegative solution of $P^\ast u=0$ in $(t_0,t_0+4r^2)\times B_{2r}(x_0)$, then
\[
\sup_{(t_0+2r^2,t_0+3r^2)\times B_r(x_0)}u \le N\inf_{(t_0,t_0+r^2)\times B_r(x_0)}u,
\]
where $N$ depends only on $d,\lambda,\omega_{\mathbf A}^x$, and $R_0$.
\end{theorem}

Since the coefficient assumption is invariant under time reversal, the corresponding estimate for $-\partial_t u+\dv^2(\mathbf A u)=0$ in $(t_0-4r^2,t_0)\times B_{2r}(x_0)$ is
\[
\sup_{(t_0-3r^2,t_0-2r^2)\times B_r(x_0)}u \le N\inf_{(t_0-r^2,t_0)\times B_r(x_0)}u.
\]

\subsection{An integral lower bound for the fundamental solution}
Let $\Gamma(t,x,s,y)$ denote the fundamental solution of $P$ constructed in \cite{DKL22}.
We recall the exponential decay estimate from \cite[Section 4.1]{DKL22},
\begin{equation}	\label{eq1317mon}
\abs{\Gamma(t,x,s,y)}\le C_0(t-s)^{-d/2} \exp\left(-\kappa_0\frac{\abs{x-y}}{\sqrt{t-s}}\right),
\qquad 0<t-s\le 1,
\end{equation}
where $C_0, \kappa_0>0$ depend only on $d,\lambda,\omega_{\mathbf A}^x$.
For any $T>0$, the same estimate holds for $0<t-s\le T$, with the constants depending additionally on $T$.
In the scalar case, $\Gamma\ge 0$ by the maximum principle.

\begin{lemma}
There exist $r_\ast\in(0,1]$, depending only on $d,\lambda,\omega_{\mathbf A}^x$, and $\mu=\mu(d)>0$ such that for every $(s,y)\in\mathbb R^{d+1}$ and $0<r\le r_\ast$,
\begin{equation}	\label{eq1813sat}
\int_{B_{\lambda^{-1/2}r}(y)} \Gamma(s+r^2,x,s,y)\,dx\ge\frac{3\mu}{4}.
\end{equation}
\end{lemma}

\begin{proof}
Fix $(s,y)$ and $0<r\le1$.
For $k\ge 0$, set
\[
r_k=2^{-k}r,\qquad I_k=(s+r_{k+1}^2,s+r_k^2],\qquad \bar{\mathbf A}(\tau)=\fint_{B_{r_k}(y)}\mathbf A(\tau,z)\,dz \quad (\tau\in I_k).
\]
Extend $\bar{\mathbf A}$ by the identity matrix outside $(s,s+r^2]$.
For $s<t$, the fundamental solution $\Phi$ of $P_0=\partial_t-\tr(\bar{\mathbf A}(t)D^2)$ is given by (see \cite[p.~48]{Krylov})
\[
\Phi(t,x,s,y)=(4\pi)^{-d/2}(\det\mathbf B_{st})^{1/2} \exp\left(-\frac14\mathbf B_{st}(x-y)\cdot(x-y)\right),
\]
where $\mathbf B_{st}=\left(\int_s^t\bar{\mathbf A}(\tau)\,d\tau\right)^{-1}$.
Set
\[
A_{k,0}=B_{r_k}(y),\qquad A_{k,m}=B_{2^m r_k}(y)\setminus B_{2^{m-1}r_k}(y),\quad m\ge 1.
\]
By differentiating the explicit formula for $\Phi$ and using uniform ellipticity, we obtain
\begin{equation}	\label{eq1625thu}
\abs{D_z^2\Phi(\tau,z,s,y)} \le Cr_k^{-d-2}e^{-c4^m},\qquad (\tau,z)\in I_k\times A_{k,m},
\end{equation}
where $C, c>0$ depend only on $d$ and $\lambda$.
Write
\[
F=\tr\left((\mathbf A-\bar{\mathbf A})D^2\Phi(\cdot,\cdot,s,y)\right),
\qquad
\bar{\mathbf A}_{k,m}(\tau)
=\fint_{B_{2^m r_k}(y)}\mathbf A(\tau,z)\,dz.
\]
Comparing the averages over the two concentric balls, we obtain, for $\tau\in I_k$,
\[
\begin{aligned}
\int_{B_{2^m r_k}(y)}\abs{\mathbf A-\bar{\mathbf A}}
&\le\int_{B_{2^m r_k}(y)}\abs{\mathbf A-\bar{\mathbf A}_{k,m}}+\abs{B_{2^m r_k}}\fint_{B_{r_k}(y)}\abs{\mathbf A-\bar{\mathbf A}_{k,m}}\\
&\le (1+2^{md})\int_{B_{2^m r_k}(y)}\abs{\mathbf A-\bar{\mathbf A}_{k,m}}.
\end{aligned}
\]
Integrating over $I_k$ and using $I_k\subset(s,s+(2^m r_k)^2]$ yields
\[
\int_{I_k}\int_{B_{2^m r_k}(y)}\abs{\mathbf A-\bar{\mathbf A}}\le C2^{m(2d+2)}r_k^{d+2}\omega_{\mathbf A}^x(2^m r_k).
\]
Combining this with \eqref{eq1625thu}, we obtain
\[
\int_{I_k}\int_{A_{k,m}}\abs F \le C2^{m(2d+2)}e^{-c4^m}\omega_{\mathbf A}^x(2^m r_k) \le Ce^{-c4^m}\omega_{\mathbf A}^x(2^m r_k),
\]
where $c$ is decreased and $C$ is increased in the last inequality, both still depending only on $d$ and $\lambda$.
Recalling that $r_k=2^{-k}r$, we sum over $k$ and $m$ to obtain
\begin{equation}	\label{eq0856fri}
\norm{F}_{L^1((s,s+r^2)\times\mathbb R^d)} \le C\sum_{m=0}^\infty e^{-c4^m}D(2^m r),
\qquad D(\rho)=\sum_{k=0}^\infty\omega_{\mathbf A}^x(2^{-k}\rho).
\end{equation}
Note that (see \cite[Lemma 2.7]{DK17}, \cite[(1.4)]{DEK21}, and \cite[p.~495]{Li})
\[
D(\rho)\le C\int_0^{2\rho} \frac{\omega_{\mathbf A}^x(\sigma)}{\sigma}\,d\sigma.
\]
For $0<r\le 1$ we have
\[
D(2^m r)\le C\left((m+1)\norm{\mathbf A}_\infty +\int_0^1\frac{\omega_{\mathbf A}^x(\sigma)}{\sigma}\,d\sigma\right).
\]
The $\mathrm{DMO}_x$ condition implies that $D(\rho)\to 0$ as $\rho\downarrow 0$.
Thus, by the dominated convergence theorem, the right-hand side of \eqref{eq0856fri} tends to zero as $r\downarrow 0$, uniformly in $(s,y)$.

Since $P\Phi=-F$, the representation formula on $(s+\varepsilon,t)$, with $t=s+r^2$ and $0<\varepsilon<r^2$, gives
\[
\Phi(t,x,s,y)=\int_{\mathbb R^d}\Gamma(t,x,s+\varepsilon,z) \Phi(s+\varepsilon,z,s,y)\,dz
-\int_{s+\varepsilon}^t\int_{\mathbb R^d}\Gamma(t,x,\tau,z)F(\tau,z)\,dz\,d\tau.
\]
As $\varepsilon\downarrow0$, the first integral converges in $L^1(\mathbb R^d)$ to $\Gamma(t,\cdot,s,y)$ by continuity of $\Gamma$ away from the pole, \eqref{eq1317mon}, and the approximate identity property of $\Phi$.
The second integral converges in $L^1(\mathbb R^d)$ by \eqref{eq0856fri} and the bound
$\int_{\mathbb R^d}\,\abs{\Gamma(t,x,\tau,z)}\,dx\le C$ from \eqref{eq1317mon}.
Thus
\[
(\Gamma-\Phi)(t,x,s,y)=\int_s^t\int_{\mathbb R^d}\Gamma(t,x,\tau,z)F(\tau,z)\,dz\,d\tau.
\]
In particular,
\begin{equation}	\label{eq1737fri}
\norm{(\Gamma-\Phi)(s+r^2,\cdot,s,y)}_{L^1(\mathbb R^d)} \le C\norm{F}_{L^1((s,s+r^2)\times\mathbb R^d)} \to 0
\end{equation}
uniformly in $(s,y)$ as $r\downarrow 0$.

Finally, the formula for $\Phi$ and \eqref{eq1431fri} yield
\[
\int_{B_{\lambda^{-1/2}r}(y)}\Phi(s+r^2,x,s,y)\,dx \ge(4\pi)^{-d/2}\int_{B_1}e^{-\abs z^2/4}\,dz=:\mu.
\]
Choose $r_\ast\in(0,1]$ so that the left-hand side of \eqref{eq1737fri} is at most $\mu/4$ for $0<r\le r_\ast$.
This proves \eqref{eq1813sat}.
\end{proof}

\subsection{Proof of Theorem~\ref{thm02}}
Under the change of variables
\[
(t,x)\mapsto(t_0+r^2t,x_0+rx),
\]
the original cylinder becomes $(0,4)\times B_2$ in the rescaled variables.
Since $r<R_0/2$, the exponential decay estimate \eqref{eq1317mon} for $0<t-s\le R_0^2$ in the original variables and the local boundedness estimate of \cite{DEK21} hold in the rescaled variables with constants depending only on $d,\lambda,\omega_{\mathbf A}^x$, and $R_0$.
Moreover, the lower bound \eqref{eq1813sat} holds in the rescaled variables for all radii not exceeding $r_\ast/r$, and hence for all radii not exceeding $2r_\ast/R_0$.
We use $\mathbf A$, $P$, and $\Gamma$ for the rescaled coefficients, operator, and fundamental solution, respectively.

Fix $s\in(0,1)$ and a nonnegative $f\in C_c^\infty(B_1)$ with $\int_{\mathbb R^d} f=1$.
Let $v$ solve
\[
\begin{cases}
Pv=0&\text{in }\,(s,4)\times B_{7/4},\\
v=0&\text{on }\,(s,4)\times\partial B_{7/4},\\
v(s,\cdot)=f&\text{in }\,B_{7/4}.
\end{cases}
\]
Let
\[
w(t,x)=\int_{B_1}\Gamma(t,x,s,y)f(y)\,dy.
\]
By the $W_p^{1,2}$ theory for $\mathrm{VMO}_x$ coefficients \cite{Krylov}, we have $v, w\in W_p^{1,2}((s,4)\times B_{7/4})$ for $p>d+2$.
In particular, they are continuous on $[s,4]\times\overline B_{7/4}$.
By the maximum principle, $0\le v\le w$.
Fix $r_0=\min\{2r_\ast/R_0,\sqrt\lambda/2\}$.
By \eqref{eq1813sat},
\[
\int_{B_{3/2}} w(s+r_0^2,x)\,dx\ge\frac{3\mu}{4}.
\]
By the maximum principle applied to $w-v$ and \eqref{eq1317mon},
\[
0 \le w-v \le \sup_{(s,s+r_0^2]\times\partial B_{7/4}}w \le Cr_0^{-d}e^{-c/r_0} \quad\text{in }(s,s+r_0^2]\times B_{7/4}.
\]
Here we used $\dist(B_1,\partial B_{7/4})=3/4$ and the fact that $h^{-d/2}e^{-c/\sqrt h}$ is increasing for sufficiently small $h>0$.
Decreasing $r_0$ if necessary, we obtain
\[
\int_{B_{3/2}}v(s+r_0^2,x)\,dx\ge\frac{\mu}{2}.
\]
The Krylov--Safonov Harnack inequality then yields
\begin{equation}	\label{eq1642mon}
v(t,x)\ge\delta_0>0,\qquad (t,x)\in(3/2,7/2)\times B_{3/2},
\end{equation}
where $\delta_0$ depends only on $d,\lambda,\omega_{\mathbf A}^x$, and $R_0$.

Let $u\ge0$ solve $P^\ast u=0$ in $(0,4)\times B_2$.
We claim that
\begin{equation}	\label{eq1756mon}
\int_{B_{7/4}}u(t,x)v(t,x)\,dx \le\int_{B_1}u(s,y)f(y)\,dy,\qquad s<t<4.
\end{equation}
Indeed, let $\beta_\varepsilon$ be a smooth convex approximation of the positive part, vanishing on $(-\infty,\varepsilon]$,
such that for $\tau\ge 0$ we have $0\le\beta_\varepsilon(\tau)\le\tau$ and $\beta_\varepsilon(\tau)\to\tau$ as $\varepsilon\downarrow 0$.
Since $v$ is continuous and vanishes on the lateral boundary, $\beta_\varepsilon(v)$ has compact spatial support in $B_{7/4}$ uniformly on $[s,t]$.
Using $\chi\beta_\varepsilon(v)$ with $\chi\in C_c^\infty((s,4))$ as test functions in $P^\ast u=0$ by density, we obtain
\[
\frac{d}{dt}\int_{B_{7/4}}u\beta_\varepsilon(v)=\int_{B_{7/4}}uP\beta_\varepsilon(v)=-\int_{B_{7/4}}u\beta_\varepsilon''(v)\mathbf A Dv\cdot Dv\le 0
\]
in the distributional sense.
Integrating from $s$ to $t$, using $v(s,\cdot)=f$ and $\supp f\subset B_1$, and letting $\varepsilon\downarrow 0$, we obtain \eqref{eq1756mon}.
By \eqref{eq1642mon} and \eqref{eq1756mon},
\[
\delta_0\int_{B_{3/2}}u(t,x)\,dx \le\int_{B_1}u(s,y)f(y)\,dy,\qquad 3/2<t<7/2.
\]
Since $s\in(0,1)$ and $f$ are arbitrary, integration in $t$ gives
\[
\fint_{(3/2,7/2)\times B_{3/2}}u \le C\inf_{(0,1)\times B_1} u.
\]
The local boundedness estimate of \cite{DEK21} and a finite covering yield
\[
\sup_{(2,3)\times B_1}u \le C\fint_{(3/2,7/2)\times B_{3/2}}u.
\]
This proves Theorem~\ref{thm02}.

\section{Gaussian bounds}\label{sec_gaussian}
Two-sided Gaussian bounds for scalar equations with $\mathrm{DMO}_x$ coefficients were established in \cite{DEK21,KLS26}.
We give alternative proofs below, with the upper bound extending to systems.

\subsection{Gaussian lower bound}
The estimate \eqref{eq1813sat} also yields a Gaussian lower bound in the scalar case.
For $0<h=t-s\le1$, apply \eqref{eq1813sat} with $r=\theta\sqrt h$, where $\theta=\min\{r_\ast,\sqrt\lambda/2\}$.
Then there exists $z\in B_{\sqrt h/2}(y)$ such that
\[
\Gamma(s+\theta^2h,z,s,y)\ge ch^{-d/2}.
\]
The Krylov--Safonov Harnack inequality yields
\begin{equation}	\label{eq0857fri}
\Gamma(t,x,s,y)\ge c_0h^{-d/2}, \qquad \abs{x-y}\le\sqrt h,\quad 0<h\le 1,
\end{equation}
where $c_0>0$ depends only on $d,\lambda$, and $\theta$.

To extend \eqref{eq0857fri} to all $x,y$ by the semigroup property as in \cite[Theorem 2.7]{FS86}, set
\[
m=\max\{1,\lceil4\abs{x-y}^2/h\rceil\},\qquad \ell=h/m,\qquad t_j=s+j\ell,\qquad x_j=y+\frac{j}{m}(x-y).
\]
For $z_j\in E_j:=B_{\sqrt\ell/4}(x_j)$, $j=1,\ldots,m-1$, with $z_0=y$ and $z_m=x$, we have
\[
\abs{z_j-z_{j-1}}\le\frac{\abs{x-y}}{m}+\frac{\sqrt\ell}{2} \le\sqrt\ell,\qquad j=1,\ldots,m.
\]
By the semigroup property, positivity, and \eqref{eq0857fri},
\[
\begin{aligned}
\Gamma(t,x,s,y) &\ge\int_{E_1\times\cdots\times E_{m-1}} \prod_{j=1}^m\Gamma(t_j,z_j,t_{j-1},z_{j-1})\,dz_1\cdots dz_{m-1}\\
&\ge(c_0\ell^{-d/2})^m \abs{B_{\sqrt\ell/4}}^{m-1}\\
&\ge c^m\ell^{-d/2} \ge ch^{-d/2}\exp\left(-C\frac{\abs{x-y}^2}h\right),
\end{aligned}
\]
where $c\in(0,1)$ and $C>0$ depend only on $d$ and $c_0$.
In the last inequality, we used $\ell\le h$ and $m\le1+4\abs{x-y}^2/h$.

\subsection{Gaussian upper bound}
The method of \cite{DKL22} applies to systems but requires Dini continuity in $x$ to obtain Gaussian upper bounds.
We show that the exponential decay estimate \eqref{eq1317mon} and the semigroup property suffice.
\begin{proposition}
Suppose that a kernel $\Gamma$ satisfies the semigroup property and \eqref{eq1317mon}.
Then there exist $C,c>0$, depending only on $C_0,\kappa_0$, and $d$, such that
\begin{equation}	\label{eq1421mon}
\abs{\Gamma(t,x,s,y)}\le C(t-s)^{-d/2} \exp\left(-c\frac{\abs{x-y}^2}{t-s}\right), \qquad 0<t-s\le 1.
\end{equation}
The result also holds for matrix-valued kernels, with $\abs{\cdot}$ denoting the Frobenius or operator norm.
\end{proposition}

\begin{proof}
Let $h=t-s\in(0,1]$, $\alpha\ge 0$, and $\vec e\in\mathbb R^d$ with $\abs{\vec e}=1$.
Set
\[
N=\max\left\{1,\left\lceil\frac{4\alpha^2h}{\kappa_0^2}\right\rceil\right\},\qquad \ell=\frac{h}{N},
\]
so that $\alpha\sqrt\ell\le\kappa_0/2$.
The estimate \eqref{eq1317mon} gives
\begin{equation}	\label{eq1405sat}
\begin{aligned}
\sup_{x,y}e^{\alpha \vec e\cdot(x-y)}\abs{\Gamma(\tau+\ell,x,\tau,y)}&\le C_0\ell^{-d/2},\\
\sup_y\int_{\mathbb R^d}e^{\alpha \vec e\cdot(x-y)}\abs{\Gamma(\tau+\ell,x,\tau,y)}\,dx&\le C_1,
\end{aligned}
\end{equation}
uniformly in $\tau$, where $C_1\ge 1$ depends only on $C_0,\kappa_0$, and $d$.
Let $t_j=s+j\ell$, $j=0,\ldots,N$, and define
\[
K_j(z_j,z_{j-1})=e^{\alpha\vec e\cdot(z_j-z_{j-1})} \abs{\Gamma(t_j,z_j,t_{j-1},z_{j-1})},\qquad j=1,\ldots,N.
\]
By the semigroup property and \eqref{eq1405sat}, with $z_0=y$ and $z_N=x$,
\[
\begin{aligned}
e^{\alpha\vec e\cdot(x-y)}\abs{\Gamma(t,x,s,y)}
&\le\int_{(\mathbb R^d)^{N-1}}\prod_{j=1}^N K_j(z_j,z_{j-1})\,dz_{N-1}\cdots dz_1\\
&\le C_0\ell^{-d/2}C_1^{N-1}\\
&\le C_0h^{-d/2}\left(1+\frac{4\alpha^2 h}{\kappa_0^2}\right)^{d/2} C_1^{4\alpha^2 h/\kappa_0^2} \le C_0h^{-d/2}e^{C_2\alpha^2 h},
\end{aligned}
\]
where $C_2>0$ depends only on $C_0,\kappa_0,d$.
For $x\ne y$, taking $\vec e=(x-y)/\abs{x-y}$ and $\alpha=\abs{x-y}/(2C_2h)$ gives \eqref{eq1421mon}.
For $x=y$, we take $\alpha=0$.
\end{proof}

By the semigroup property and the convolution formula for Gaussian kernels, both bounds extend to $0<t-s\le T$ for any $T>1$, with constants depending additionally on $T$.
Since the proof of the upper bound does not require positivity, the kernels constructed in \cite{DKL22} under the $\mathrm{DMO}_x$ assumption satisfy Gaussian upper bounds for both scalar equations and systems.

\appendix
\section{Dini mean oscillation in $L^1$ and $L^p$}	\label{sec_a}
For $1\le p<\infty$ and $f\in L^p_{\loc}(\mathbb R^d)$, set
\[
\omega_{f,p}(r)=\sup_{x\in\mathbb R^d} \left(\fint_{B_r(x)} \abs{f- (f)_{B_r(x)}}^p\right)^{1/p},\qquad (f)_B=\bar f_B=\fint_B f.
\]
Note that $\omega_{f,1}=\omega_f$.
We write $f\in\mathrm{DMO}_p$ if
\[
\int_0^1 \frac{\omega_{f,p}(r)}{r}\, dr<\infty.
\]
Thus $\mathrm{DMO}_1=\mathrm{DMO}$, and by H\"older's inequality, $\mathrm{DMO}_p\subset\mathrm{DMO}$ for $p>1$.
Recall that, by the John--Nirenberg inequality \cite{JN61}, the BMO seminorms defined using $L^p$ mean oscillations are equivalent for all $p\in[1,\infty)$.
However, the local John--Nirenberg inequality controls $\omega_{f,p}(r)$ in terms of $\sup_{0<s\le r}\omega_f(s)$ rather than $\omega_f(r)$ alone.
The following example shows that the corresponding equivalence fails for Dini mean oscillation.

\begin{proposition}
There exists a nonnegative function $f\in C_c(\mathbb R^d)\cap\mathrm{DMO}$ such that $f\notin\mathrm{DMO}_p$ for every $p>1$.
\end{proposition}

\begin{proof}
It suffices to consider the case $d=1$.
Indeed, suppose that $f_1$ is a one-dimensional example with the required properties.
For $d>1$, set $f(x)=f_1(x_1)\eta(x')$, where $\eta\in C_c^\infty(\mathbb R^{d-1})$, $0\le\eta\le 1$, and $\eta=1$ near the origin.
Writing $Q_r(x)=x+(-r,r)^d$, we have, for sufficiently small $r$,
\[
\sup_{x\in\mathbb R^d}\fint_{Q_r(x)} \abs{f-(f)_{Q_r(x)}}\le C(\omega_{f_1}(r)+r),
\]
and
\[
\sup_{x_1\in\mathbb R} \left(\fint_{Q_r(x_1,0)} \abs{f-(f)_{Q_r(x_1,0)}}^p\right)^{1/p}=\omega_{f_1,p}(r).
\]
The comparison of mean oscillations over balls and cubes shows that $f$ has the required properties.

We therefore assume $d=1$.
Fix $\phi\in C_c^\infty((-1/2,1/2))$ with $0 \le\phi\le 1$ and $\phi=1$ on $[-1/4,1/4]$.
For an integer $m \ge 4$, set
\[
g_m(x)=\sum_{k=0}^{2^m-1}\phi\left(\frac{x-(k+1/2)2^{-m}}{\delta}\right),\qquad \delta=2^{-m}/m.
\]
The $k$th term is supported on an interval of length $\delta$ contained in $(k2^{-m},(k+1)2^{-m})$.
In particular, $g_m\in C_c^\infty((0,1))$ and the terms have disjoint supports.
Thus,
\[
0\le g_m\le1,\qquad \norm{g_m'}_{L^\infty}\le C/\delta,\qquad \norm{g_m}_{L^1}\le 2^m\delta=1/m.
\]
An interval $I$ of length $2r$ intersects at most $2^{m+1}r+2$ of the intervals $(k2^{-m},(k+1)2^{-m})$.
Hence
\[
\abs{I\cap\supp g_m}\le (2^{m+1}r+2)\delta=2r/m+2\delta.
\]
Since $0\le g_m\le 1$, it follows that
\begin{equation}	\label{eq1027mon}
\fint_I\, g_m\le \frac{2r/m+2\delta}{2r}=\frac{1}{m}+\frac{\delta}{r}.
\end{equation}
Combining this with the estimates
\[
\fint_I \;\abs{g_m-(g_m)_I}  \le\min\left\{2r\norm{g_m'}_{L^\infty},\,2\fint_I\, g_m\right\},
\]
we obtain
\[
\omega_{g_m}(r)\le C
\begin{cases}
r/\delta, & 0<r\le \delta,\\ \delta/r+1/m, & \delta<r\le 1,\\ 1/(mr), & r>1.
\end{cases}
\]
Consequently,
\begin{equation}	\label{eq1645fri}
\int_0^\infty \omega_{g_m}(r)\,\frac{dr}{r} \le C\left(1+\frac{\log(1/\delta)}m\right)=C\left(1+\log 2+\frac{\log m}{m}\right)\le C.
\end{equation}

On the other hand, for $2^{-m}\le r\le1/4$, let $I=(1/2-r,1/2+r)$.
Since $r\ge 2^{-m}$ and $m\ge 4$, it follows from \eqref{eq1027mon} that $(g_m)_I\le 1/2$.
Moreover, $I$ contains $2\lfloor 2^mr\rfloor\ge 2^mr$ dyadic intervals of length $2^{-m}$, on each of which $g_m=1$ on an interval of length $\delta/2$.
Hence, for $1\le p<\infty$,
\begin{equation}	\label{eq1650fri}
\left(\fint_I\,\abs{g_m-(g_m)_I}^p\right)^{1/p} \ge \frac12\left(\frac{2^mr\cdot \delta/2}{2r}\right)^{1/p} =\frac12\left(\frac{1}{4m}\right)^{1/p}.
\end{equation}

Now set $\ell_n=2^{-n-2}$ and
\[
f(x)=\sum_{n=2}^\infty \frac{1}{n^2}\, g_{2^n}\left(\frac{x-2^{-n}}{\ell_n}\right).
\]
The terms have disjoint supports in $(0,1)$ and the series converges uniformly, so $f\in C_c(\mathbb R)$.
By subadditivity of mean oscillation, scaling, and \eqref{eq1645fri},
\[
\int_0^1\omega_{f}(r)\,\frac{dr}{r} \le \sum_{n=2}^\infty\frac{1}{n^2} \int_0^\infty\omega_{g_{2^n}}(r)\,\frac{dr}{r}<\infty.
\]
Since only the $n$th term contributes on $(2^{-n},2^{-n}+\ell_n)$, we may use the change of variables $\rho=r/\ell_n$ and set $I_\rho=(1/2-\rho,1/2+\rho)$.
By scaling and \eqref{eq1650fri}, we obtain, for $p>1$,
\[
\begin{aligned}
\int_0^1\omega_{f,p}(r)\,\frac{dr}{r} \ge\int_{2^{-2^n}\ell_n}^{\ell_n/4}\omega_{f,p}(r)\,\frac{dr}{r}
&\ge\frac{1}{n^2}\int_{2^{-2^n}}^{1/4}\left(\fint_{I_\rho}\abs{g_{2^n}-(g_{2^n})_{I_\rho}}^p\right)^{1/p}\frac{d\rho}{\rho}\\
&\ge\frac{(2^n-2)\log 2}{2n^2(4\cdot 2^n)^{1/p}} \ge\frac{c_p}{n^2}\,2^{n(1-1/p)}.
\end{aligned}
\]
Letting $n\to\infty$, we conclude that $f\notin\mathrm{DMO}_p$ for any $p>1$.
\end{proof}

Since $0\le f\le 1$, taking $\mathbf A=(1+f)\mathbf I$ gives the corresponding examples for the elliptic and parabolic coefficient assumptions.

\section*{Use of AI tools}
Large language models (LLMs) played a significant role in the discovery of the counterexample in Appendix A.

\enlargethispage{\baselineskip}


\end{document}